\documentclass[10pt,letterpaper]{amsart}
\usepackage[T1]{fontenc}
\usepackage{lmodern,amssymb,microtype,needspace}
\usepackage[hidelinks]{hyperref}
\usepackage{tikz-cd}
\newtheorem{theorem}{Theorem}[section]
\newtheorem{corollary}{Corollary}[section]
\newtheorem{proposition}{Proposition}[section]
\newtheorem{lemma}[corollary]{Lemma}
\theoremstyle{definition}
\newtheorem{definition}{Definition}[section]
\newtheorem{question}{Question}
\newtheorem*{assumption}{Assumption}
\theoremstyle{remark}

\numberwithin{equation}{section}
\title{Stable sets and rational laminations of polynomials}
\hypersetup{pdftitle={Stable sets and rational laminations of polynomials},
  pdfauthor={Jie Cao, Yan Gao, and Jinsong Zeng}}
\author{Jie Cao}
\author{Yan Gao}
\author{Jinsong Zeng}
\address{School of Mathematical Sciences, Shenzhen University, Shenzhen 518060, Guangdong, China}
\email[Jie Cao]{mathcj@foxmail.com}
\email[Yan Gao]{gyan@szu.edu.cn}
\email[Jinsong Zeng]{jinsongzeng@163.com}
\date{}
\begin{document}
\begin{abstract}
Let \(f\) be a polynomial with connected Julia set. We prove that $f$ is non-renormalizable if it has trivial rational lamination. The result follows from a limb decomposition of \(K_f\) at a stable set established in this paper.
 As an application, we give a criterion for the
absence of a \(1\)-renormalization at a nonrepelling fixed point
in terms of periodic cutpoints and nonrepelling cycles.
\end{abstract}
\maketitle

\section{Introduction}\label{sec:main}
Throughout this paper, let \(f\) denote a monic centered polynomial of degree
\(d\ge2\) with connected Julia set \(J_f\). We write \(K_f\) for its
filled Julia set and \(\Omega_f\) for its basin of infinity.

\subsection{Stable sets and their limbs}
The \emph{rational lamination} of \(f\) is an equivalence relation on
\(\mathbb Q/\mathbb Z\) such that two angles are equivalent if and only if
their external rays land together \cite{Kiw01}.
It is \emph{trivial} if all classes are singletons.

\begin{question}\label{que:small-filled-julia-set}
\emph{Can \(f\) be renormalizable if its rational lamination is trivial?}
\end{question}

Here \(f\) is \emph{renormalizable} if it admits a polynomial-like restriction \(g=f^p|_U:U\to V\) of degree at least \(2\) whose filled Julia set \(K_g\)  is connected and not equal to $K_f$, where \(p\ge1\) and \(U\Subset V\) are disks. Such a restriction \(g\) is called a \emph{\(p\)-renormalization} of \(f\) and $K_g$ is a \emph{small filled Julia set} of $f$. 

For $d=2$, the answer to this question is negative, and polynomials with trivial rational lamination are contained in the closure of the central hyperbolic component. 

 In the cubic case, Blokh, Oversteegen and Timorin proved that if \(f\) has trivial rational lamination and admits a \(1\)-renormalization, then the critical point of $f$ outside the corresponding small filled Julia set is recurrent \cite[Theorem~1.2]{BOT23}.

If \(g\) is a \(1\)-renormalization of \(f\), then \(\partial K_g\subset J_f\) and \(K_g\) is a component of \(f^{-1}(K_g)\).
These properties motivate the following definition.

\begin{definition}\label{def:stable}
A \emph{stable set} for \(f\) is a full continuum
\(E\subsetneq K_f\) with \(\partial E\subset J_f\) such that $E$ itself is
 a component of \(f^{-1}(E)\) and \(\delta:=\deg(f|_E)\ge2\).
\end{definition}

According to \cite[Theorem~B]{BOPT16}, a stable set \(E\) of $f$ is the filled Julia set of a \(1\)-renormalization of $f$
if and only if \(E\) contains all immediate parabolic basins of \(f\)
at parabolic periodic points in \(E\).

In Lomonaco's cubic example \cite{Lom15}, a quadratic parabolic-like restriction has filled Julia set containing the parabolic fixed point but excluding its attracting petal. This stable set is not the filled Julia set of any \(1\)-renormalization.
For pinched polynomial-like maps \cite[\S3.4]{BLLM} and pinched period-one
renormalizations of Schwarz reflections \cite[\S9.2]{LMM}, the filled
Julia set is its own preimage under the restricted map. For a stable
set \(E\), the component condition in Definition~\ref{def:stable}
likewise gives \(f^{-1}(E)\cap U=E\) for some neighborhood \(U\) of \(E\).


Our main result gives a negative answer to Question~\ref{que:small-filled-julia-set} in any degree.
\begin{theorem}\label{thm:trivial}
If $f$ has a stable set, then its rational lamination is nontrivial.
\end{theorem}

This theorem is an immediate consequence of the following result.

\begin{proposition}\label{pro:main}
Let \(E\) be a stable set for \(f\). For each \(z\in K_f\setminus E\), there are two
distinct rational external rays of \(f\) landing at a common point
\(x\in\partial E\). Together with \(x\), they separate \(z\) from
\(E\setminus\{x\}\).
\end{proposition}

A \emph{rational ray pair} consists of two distinct rational external rays and their common landing point, called the \emph{root} of the pair. Proposition~\ref{pro:main} is equivalent to the identity
\[
  E=K_f\cap\bigcap\overline{S_f(\theta,\theta')},
\]
where the intersection runs over rational ray pairs with root
\(x\in\partial E\) for which one open sector, denoted by \(S_f(\theta,\theta')\), contains \(E\setminus\{x\}\).

Suppose \(S_f(\theta,\theta')\) is minimal among these sectors
with root \(x\). We call
\[
 L=K_f\setminus S_f(\theta,\theta')
\]
a \emph{limb} of \(E\), with \emph{root} \(x_L=x\in\partial E\).
Each limb is a nonsingleton full continuum. Distinct limbs can meet only
at a common root.

\begin{corollary}\label{cor:limbs}
Let \(E\) be a stable set for \(f\). Then \(K_f\) has the disjoint decomposition
\[
 K_f=E\cup\bigcup_L\bigl(L\setminus\{x_L\}\bigr),
\]
where \(L\) ranges over all limbs of \(E\).
For each limb \(L\) and \(n\ge1\), \(f^n\) maps the rational ray pair
defining \(L\) onto the  ray pair defining a limb of \(E\)
with root \(f^n(x_L)\).
\end{corollary}

Roesch and Yin proved a limb decomposition for bounded periodic critical
Fatou components \cite[Theorem~B]{RY22}. Cao, Wang and Yin obtained
such a decomposition at every level of their Fatou trees
\cite[Theorem~1.4 and Remark~1.2]{CWY25}.

\subsection{An application to renormalization}
Let \(z_*\) be a nonrepelling fixed point of \(f\). We say that \(f\)
admits a \(1\)-renormalization at \(z_*\) if \(z_*\in K_g\) for some
\(1\)-renormalization \(g\) of \(f\).

In the space of monic centered polynomials of degree \(d\), let
\(\mathcal H_d\) denote the hyperbolic component
containing \(z\mapsto z^d\). Blokh et al.~\cite[Theorem~A]{BOPT14} gave  necessary conditions
for maps contained in \(\overline{\mathcal H_d}\): if $f\in\overline{\mathcal H_d}$, then it has a nonrepelling fixed point $z_*$ and satisfies
\begin{itemize}
\item [(P1)] $K_f$ has no repelling periodic cutpoint;
\item [(P2)] each nonrepelling
cycle other than \(\{z_*\}\) is parabolic
with multiplier \(1\).
\end{itemize} 

\Needspace{8\baselineskip}
\begin{theorem}\label{thm:growing-tree}
Let \(z_*\) be a nonrepelling fixed point of \(f\). The following are equivalent.
\begin{enumerate}
\renewcommand{\labelenumi}{\textup{(\roman{enumi})}}
\item $f$ satisfies  (P1), (P2) and the following property (P3):
at each parabolic periodic cutpoint \(x\) of \(K_f\), every
component of \(K_f\setminus\{x\}\) not containing \(z_*\) contains
an immediate parabolic basin of \(x\).

\item \(f\) admits no \(1\)-renormalization at \(z_*\).

\item The maximal growing tree of $f$ at $z_*$ coincides with \(K_f\).
\end{enumerate}
Moreover, if \(f\in\overline{\mathcal H_d}\), there is a nonrepelling fixed point \(z_*\) for which \textup{(i)}--\textup{(iii)} hold.
\end{theorem}

The maximal growing tree  of $f$ at $z_*$ is constructed in
Section~\ref{sec:growing-tree}, which is exactly the maximal Fatou tree defined in \cite{CWY25} when \(z_*\) is attracting or parabolic.

For $d=3$, conjugating by the translation \(w\mapsto w+z_*\)
places the chosen fixed point at \(0\) and gives the family 
\[
 \mathcal F=\{z\mapsto\lambda z+bz^2+z^3:\lambda, b\in\mathbb C\}
\]
Let \(\mathcal H_3^{\circ}\subset \mathcal F\) be the central hyperbolic component. Blokh et al.~\cite{BOPT14} conjectured that \(f\in\mathcal F\) with connected Julia set lies in \(\overline{\mathcal H_3^{\circ}}\) precisely if \(|f'(0)|\leq 1\) and \(f\) satisfies (P1) and (P2) at \(z_*=0\). Indeed, in the cubic case, (P1) and (P2) imply (P3) (at the same nonrepelling
fixed point). Moreover, when \(\lvert f'(0)\rvert\leq1\),
the implication from Theorem~\ref{thm:growing-tree}\,\textup{(ii)}
to (P1) and (P2) also follows from \cite[Theorem~2.5]{BOT22}.

\section{Marked rays and the external map}\label{sec:external}
Let \(E\) be a stable set for \(f\).
By definition, \(E\) cannot be a singleton. Otherwise \(\delta\ge2\)
would make its only point a superattracting fixed point, contrary to
\(\partial E\subset J_f\).

\begin{lemma}\label{lem:periodic-ray}
There exists a periodic external ray of \(f\) landing at a repelling or parabolic
periodic point on \(\partial E\).
\end{lemma}
\begin{proof}
By \cite[Theorem~18.11]{Mil06}, it suffices to find a repelling or parabolic periodic point on \(\partial E\).
Any parabolic periodic point in \(E\) lies in \(E\cap J_f=\partial E\).
Suppose \(E\) contains no parabolic periodic point. Since \(\partial E\subset J_f\), every
Fatou component meeting \(E\) lies in \(E\). By \cite[Theorem~B]{BOPT16},
we have \(E=K_g\) for a \(1\)-renormalization \(g\).
The repelling periodic points of \(g=f|_U\)
are dense in \(J_g=\partial E\) \cite[\S5.3, p.~72]{McM94}.
\end{proof}

Fix a conformal map
\[
 \phi:\mathbb C\setminus E\longrightarrow
       \mathbb C\setminus\overline{\mathbb D},\qquad \phi(\infty)=\infty .
\]
Since \(E\) is a component of \(f^{-1}(E)\) and there are at most \(d\)
such components, \(f^{-1}(E)=E\) near \(E\). Thus \(\phi\circ f\circ\phi^{-1}\)
is defined on an outer collar of the unit circle. Its modulus tends to
\(1\) as \(|w|\searrow1\), so Schwarz reflection gives a holomorphic
extension \(F\) across the circle. The restriction \(T=F|_{\partial\mathbb D}\)
is the \emph{external map} of \(E\). It is a real-analytic covering of
degree \(\delta\). The next lemma follows from
\cite[Definition~3.4 and Corollary~3.6]{BOTcut} applied to the locally
fully invariant continuum \(\partial E\subset J_f\), whose topological
hull is \(E\).

\begin{lemma}\label{lem:circle-labels}
For any fixed point \(p\) of \(T\), there is an orientation-preserving
conjugacy from \(T\) to \(t\mapsto\delta t\) on \(\mathbb R/\mathbb Z\)
that sends \(p\) to \(0\).
\end{lemma}

Choose a ray \(R_f(\theta_0)\) as in Lemma~\ref{lem:periodic-ray}.
The map \(T\) has only finitely many parabolic periodic points
\cite[Theorem~2.1 and Corollary~2.2]{LPS}. Choose \(q\) to be a common
multiple of the periods of these points and of \(R_f(\theta_0)\).
The map \(f^q\) has the same external rays as \(f\), and \(E\) is a
stable set of degree \(\delta^q\) for \(f^q\).
Until the end of the proof of Proposition~\ref{prop:irrational},
we write \(f\) for \(f^q\) and keep the same notation.
\begin{assumption}
The ray \(R_f(\theta_0)\) is fixed by \(f\), and every parabolic periodic
point of \(T\) is fixed by \(T\).
\end{assumption}

Let \(B_f\) be the normalized B\"ottcher coordinate of \(f\).
For \(0\le\ell<h\), let \(R_f(\theta;(\ell,h])\) denote the segment
of \(R_f(\theta)\) with Green potential in \((\ell,h]\). For
\(\ell=0\) this is the \emph{ray tail} up to potential \(h\).

\begin{lemma}[{\cite[Proposition~2.4]{BL14}}]\label{lem:ray-length}
We have
\[
  \lim_{h\searrow0}\ \max_{\theta\in\mathbb R/\mathbb Z}
  \operatorname{length}\bigl(R_f(\theta;(h/d,h])\bigr)=0.
\]
\end{lemma}

An external ray of \(f\) is \emph{marked} if it lands on \(\partial E\)
and some iterate of \(f\) maps it onto the fixed ray \(R_f(\theta_0)\).
The image \(\phi(R_f(\theta_0))\) lands on \(\partial\mathbb D\)
\cite[Corollary~6.4]{McM94}. Choose the conjugacy in
Lemma~\ref{lem:circle-labels} that sends this landing point to \(0\).
Write \(w_t\in\partial\mathbb D\) for the point with label
\(t\in\mathbb R/\mathbb Z\). Thus \(T(w_t)=w_{\delta t}\).

For each \(n\ge0\), the \(\phi\)-image of a sufficiently short tail of
\(R_f(\theta_0)\) has \(\delta^n\) lifts under \(F^n\) near the model
circle \(\partial\mathbb D\). These are the \(\phi\)-images of marked ray
tails. One lands at each \(w_t\) with \(t=k/\delta^n\), \(0\le k<\delta^n\).
We call each such \(t\) a \emph{marked label} and write \(\theta(t)\)
for the external angle of the corresponding marked ray.
Since the marked rays are disjoint, \(t\mapsto\theta(t)\) preserves
cyclic order. We have
\[
 \theta(0)=\theta_0,\qquad d\theta(t)=\theta(\delta t)\pmod 1.
\]

\subsection{Impressions}\label{sec:impressions}
For \(t\in\mathbb R/\mathbb Z\), choose strictly monotone sequences of
marked labels \(t_n\nearrow t\) and \(t'_n\searrow t\)
and Green potentials \(h_n\searrow0\) for \(f\).
Let \(D_n\) be the bounded component of
\[
 \mathbb C\setminus\bigl(E\cup R_f(\theta(t_n))\cup R_f(\theta(t'_n))
             \cup B_f^{-1}(e^{h_n}\partial\mathbb D)\bigr)
\]
that meets \(R_f(\theta(t_{n+1}))\).
The \(\phi\)-images of the two bounding rays land at distinct points of
the model circle, so \(\phi(D_n)\) is a Jordan domain in the \(\phi\)-plane.
Define the \emph{impression} \(I_t\) and the \emph{model limb}
\(\mathcal I_t\) by
\[
 I_t=\bigcap_n\overline{D_n},\qquad
 \mathcal I_t=\bigcap_n\overline{\phi(D_n)} .
\]
By cyclic order, these \(D_n\) are nested. Both intersections are
independent of the choices \(\{t_n\}\) and \(\{t_n'\}\).

\begin{lemma}\label{lem:model}
For every \(t\in\mathbb R/\mathbb Z\),
\[
 \mathcal I_t\cap\partial\mathbb D=\{w_t\},\qquad
 \mathcal I_t\setminus\{w_t\}=\phi(I_t\setminus E).
\]
In particular, \(\mathcal I_t=\{w_t\}\) if and only if \(I_t\subset E\).
The model limbs give the disjoint decomposition
\[
 \phi(K_f\setminus E)\cup\partial\mathbb D
       =\bigcup_{t\in\mathbb R/\mathbb Z}\mathcal I_t .
\]
\end{lemma}
\begin{proof}
The \(\phi\)-images of the two bounding rays land at \(w_{t_n}\) and
\(w_{t'_n}\). By cyclic order, the arc \(\overline{\phi(D_n)}\cap\partial\mathbb D\)
corresponds to \([t_n,t'_n]\) in the circle coordinate of
Lemma~\ref{lem:circle-labels}. These intervals shrink to \(t\), giving
the first identity. The second follows from the definitions, since
\(\phi\) is a homeomorphism on \(\mathbb C\setminus E\).
Together the two identities give the singleton criterion.

For each \(z\in K_f\setminus E\), the label intervals of the nested sectors
containing \(z\) shrink to the unique \(t\) with \(z\in I_t\).
Since \(h_n\to0\), each \(I_t\) lies in \(K_f\).
The two identities now give the decomposition.
\end{proof}

\subsection{Uniform control of marked ray tails}

We seek a common potential \(h\) up to which all marked ray tails stay
near \(E\). Height in the \(\phi\)-plane controls each pullback up to
potential \(h/d\). Lemma~\ref{lem:ray-length} then lets us extend each
tail to potential \(h\).

\begin{lemma}[{\cite[Theorem~2.1 and Corollary~2.2]{LPS}}]\label{lem:circle-coordinate}
There is an orientation-preserving real-analytic diffeomorphism \(\chi\)
of \(\partial\mathbb D\) such that \(\chi\circ T\circ\chi^{-1}\) has
angular derivative greater than one except at its parabolic fixed points.
\end{lemma}

Extend \(\chi\) biholomorphically to a collar of \(\partial\mathbb D\).
On the universal cover of this collar, use the strip coordinate
\(u=x+iy\) given by \(\chi(w)=e^{-2\pi i u}\).
This gives the covering projection \(u\mapsto w=\pi(u)\).
Near the real axis, \(F\) lifts through \(\pi\) to a holomorphic map \(H\), with
\[
      \pi(u)=\chi^{-1}\!\left(e^{-2\pi i u}\right),
      \qquad \pi\circ H=F\circ\pi.
\]
For \(z\notin E\) sufficiently close to \(E\), set \(w=\phi(z)\) and
choose \(u\) with \(\pi(u)=w\). The following diagram commutes.
\[
\begin{tikzcd}[column sep=3.8em,row sep=2.6em,arrows={mapsto}]
 z \arrow[r,"\phi"] \arrow[d,"f"'] &
 w \arrow[r,"\chi"] \arrow[d,"F"'] &
 e^{-2\pi i u} \arrow[d,"\chi\circ F\circ\chi^{-1}"{inner sep=2pt}] &
 u \arrow[l,"{\exp(-2\pi i\,\cdot)}"'] \arrow[d,"H"]
   \arrow[ll,out=120,in=60,looseness=0.4,"\pi"'] \\
 f(z) \arrow[r,"\phi"'] &
 F(w) \arrow[r,"\chi"'] &
 e^{-2\pi i H(u)} &
 H(u) \arrow[l,"{\exp(-2\pi i\,\cdot)}"]
   \arrow[ll,out=240,in=300,looseness=0.4,"\pi"]
\end{tikzcd}
\]
The half-strip \(y>0\) corresponds to the exterior of the unit circle.
Set \(y(z)=\textup{Im}(u)\). Then \(y(f(z))=\textup{Im}(H(u))\).

\begin{lemma}\label{lem:height}
For \(z\in\overline{\Omega_f}\setminus E\) sufficiently close to \(E\),
\begin{equation}\label{eq:height}
                       y(f(z))>y(z).
\end{equation}
\end{lemma}

\begin{proof}
At a parabolic fixed point of \(T\), center the strip coordinate at a
lift of the fixed point and choose \(H\) fixing \(0\). Then \(H'(0)=1\),
while \(H'(x)>1\) for all sufficiently small real \(x\ne0\) by
Lemma~\ref{lem:circle-coordinate}. Hence
\[
   H(u)=u+a u^{2m+1}+R(u),\qquad a>0,\quad m\ge1.
\]
Write \(u=re^{i\vartheta}\) with \(0<\vartheta<\pi\). The remainder
\(R(u)=O(u^{2m+2})\) is real on the real axis and satisfies
\(\lvert R'(u)\rvert=O(|u|^{2m+1})\). Integrating along the vertical
segment from \(\textup{Re}(u)\) to \(u\) gives
\[
 |\textup{Im}(R(u))|
 \le \int_0^{\textup{Im}(u)}|R'(\textup{Re}(u)+it)|\,dt
 \le C r^{2m+1}\,\textup{Im}(u).
\]
Thus
\[
 \frac{\textup{Im}(H(u))-\textup{Im}(u)}{\textup{Im}(u)}
 = r^{2m}\left(a\frac{\sin((2m+1)\vartheta)}{\sin\vartheta}+O(r)\right).
\]
The sine quotient equals \(1\) at each repelling direction
\(\vartheta=k\pi/m\) in \((0,\pi)\) and tends to \(2m+1\) at \(0\) and
\(\pi\). Hence it is bounded below by some \(\epsilon_0>0\) on narrow cones about
the repelling directions. On these cones,
\[
  \textup{Im}(H(u))-\textup{Im}(u)\ge r^{2m}\,\textup{Im}(u)(a\epsilon_0-Cr)>0
\]
for all sufficiently small \(r\).

In an attracting petal of \(H\) at \(0\), use the coordinate
\(w=W(u)=-1/(2ma u^{2m})\). The map becomes \(w\mapsto w+1+o(1)\)
\cite{Mil06}. For fixed \(M>0\), the region
\(\textup{Re}(w)+M|\textup{Im}(w)|>L\) is forward invariant for all
large \(L\). For large \(M\), the preimage of this region under \(W\) contains the
closed sectors between the repelling cones near \(0\).
For these points \(u\) with \(\textup{Im}(u)>0\), the \(F\)-orbit of
\(\pi(u)\) stays in the outer collar. The corresponding points
\(\phi^{-1}(\pi(u))\) have bounded \(f\)-orbits and form an open set in
\(\operatorname{int}K_f\setminus E\).
This proves \eqref{eq:height} near each parabolic fixed point.

Now let \(I\subset\partial\mathbb D\) be a compact arc containing no
parabolic fixed point of \(T\). By Lemma~\ref{lem:circle-coordinate},
\(\inf_{x\in\pi^{-1}(I)} H'(x)>1\). Since \(H\) is real on the real axis,
\[
  \frac{\textup{Im}(H(x+iy))}{y}\to H'(x)
  \qquad\text{uniformly for }x\in\pi^{-1}(I)\text{ as }y\searrow0.
\]
Thus \(\textup{Im}(H(x+iy))>y\) for all such \(x\)
and all sufficiently small \(y>0\). Finitely many such arcs cover the circle
outside the parabolic neighborhoods, which gives \eqref{eq:height} in a
sufficiently thin outer collar.
\end{proof}

By Lemma~\ref{lem:height}, a point of \(J_f\setminus E\) eventually
leaves any sufficiently thin closed neighborhood of \(E\).

\begin{lemma}\label{lem:tails}
For every neighborhood \(V\) of \(E\) there is an \(h>0\) such that
all marked ray tails up to potential \(h\) lie in \(V\).
\end{lemma}

\begin{proof}
For small \(b>0\), let \(V_b\) be the Jordan domain around \(E\)
bounded by the curve \(y(z)=b\) in the original plane.
Choose \(b\) so that \(\overline{V_b}\subset V\).
By Lemma~\ref{lem:height} and compactness, we can choose \(b'<b\) close
enough to \(b\) so that
\begin{equation}\label{eq:crossing}
 f\bigl(\partial V_{b'}\cap\overline{\Omega_f}\bigr)
     \cap\overline{V_b}=\emptyset .
\end{equation}
By Lemma~\ref{lem:ray-length}, we may choose \(h>0\) so that
\(R_f(\theta_0;(0,h])\subset V_b\) and
\[
  \max_{\theta\in\mathbb R/\mathbb Z}
  \operatorname{length}\bigl(R_f(\theta;(h/d,h])\bigr)
  <\operatorname{dist}(\overline{V_{b'}},\partial V_b).
\]
If a marked ray tail up to potential \(h\) lies in \(V_b\), each marked
lift lies in \(V_{b'}\) up to potential \(h/d\). Indeed, the lift lands on
\(\partial E\). A first crossing of \(\partial V_{b'}\) would map
into \(V_b\), contrary to \eqref{eq:crossing}.
The lifted ray segment from potential \(h/d\) to \(h\) starts in
\(V_{b'}\). The length bound keeps this segment from reaching \(\partial V_b\).
Thus the lifted ray tail up to potential \(h\) lies in \(V_b\).
Induction over the successive lifts proves the lemma.
\end{proof}
\section{The structure of model limbs}\label{sec:model-limbs}

For \(t\in\mathbb R/\mathbb Z\), use the marked labels \(t_n\nearrow t\),
\(t'_n\searrow t\) and potentials \(h_n\searrow0\) defining \(D_n\)
in Section~\ref{sec:impressions}. Set
\[
 \theta^-(t)=\lim_{n\to\infty}\theta(t_n),\qquad
 \theta^+(t)=\lim_{n\to\infty}\theta(t'_n).
\]
By cyclic order these limits are independent of the sequences. The
counterclockwise arcs \([\theta^-(t),\theta^+(t)]\) have disjoint
interiors for distinct \(t\), with \([\theta,\theta]=\{\theta\}\).
Passing to the limit in the angle relation for marked labels gives
\begin{equation}\label{eq:endpoint-dynamics}
 d\theta^\pm(t)=\theta^\pm(\delta t)\pmod 1.
\end{equation}

Parametrize \(\phi(R_f(\alpha))\) by Green potential, writing
\(\gamma_\alpha(s)=\phi(B_f^{-1}(e^{s+2\pi i\alpha}))\) for \(s>0\).
By Section~\ref{sec:external}, the \(\phi\)-image of the marked ray
with label \(t\) lands at \(w_t\). Thus \(\gamma_{\theta(t)}\) extends
continuously to \(s=0\) with \(\gamma_{\theta(t)}(0)=w_t\).
The next lemma shows that \(\gamma_{\theta^-(t)}\) and
\(\gamma_{\theta^+(t)}\) land on the model circle for every
\(t\in\mathbb R/\mathbb Z\).

\begin{lemma}\label{lem:limiting-rays}
For every \(t\in\mathbb R/\mathbb Z\), the curves \(\gamma_{\theta^-(t)}\)
and \(\gamma_{\theta^+(t)}\) extend continuously to \(s=0\) with common
value \(w_t\in\partial\mathbb D\). Moreover, we have
\[
 \gamma_{\theta(t_n)}\longrightarrow\gamma_{\theta^-(t)},\qquad
 \gamma_{\theta(t'_n)}\longrightarrow\gamma_{\theta^+(t)}
\]
uniformly on \([0,h]\) for every \(h>0\). In particular, if \(\theta^-(t)=\theta^+(t)\),
then \(I_t\subset E\).
\end{lemma}

\begin{proof}
By Lemma~\ref{lem:model}, the nested compact sets
\[
 C_m=\overline{\phi(D_m)}\cap\{1\le |w|\le 1+1/m\}
\]
have intersection \(\{w_t\}\). By Lemma~\ref{lem:tails}, choose
\(0<a_m<h_m\) so that the \(\phi\)-images of all marked ray tails up to potential
\(a_m\) lie in \(1<|w|<1+1/m\). For \(n>m\), the marked ray tails
with labels \(t_n,t'_n\) up to potential \(a_m\) lie in \(D_m\) by
cyclic order. Hence their \(\phi\)-images lie in \(C_m\).
At each fixed \(s\in(0,a_m]\), continuity in the external angle gives
\(\gamma_{\theta^\pm(t)}(s)\in C_m\). Since \(\operatorname{diam} C_m\to0\),
both limiting curves land at \(w_t\).

For \(n>m\), the images of the two marked rays and their limiting curves
all lie in \(C_m\) for \(s\in[0,a_m]\), including \(s=0\) by continuity.
On compact intervals of positive potential, convergence is uniform by
the B\"ottcher coordinate. Since \(\operatorname{diam}C_m\to0\), convergence
is uniform on \([0,h]\) for every \(h>0\).

If \(\theta^-(t)=\theta^+(t)\), the convergence above allows us to choose
the marked labels \(t_n\nearrow t\) and \(t'_n\searrow t\) for the prescribed
potentials \(h_n\) so that the resulting domains \(\phi(D_n)\)
shrink to \(w_t\). Thus \(\mathcal I_t=\{w_t\}\), and Lemma~\ref{lem:model}
gives \(I_t\subset E\).
\end{proof}

\begin{proposition}\label{prop:rational}
Let \(t\in\mathbb Q/\mathbb Z\). If \(\mathcal I_t=\{w_t\}\), there is
a unique rational angle \(\theta\) for which \(\phi(R_f(\theta))\)
lands at \(w_t\). Otherwise there is a unique rational ray pair of \(f\)
with the following properties.
\begin{enumerate}
\item The root \(x\) belongs to \(\partial E\), and the ray pair
separates \(I_t\setminus E\) from \(E\setminus\{x\}\).
\item The \(\phi\)-images of the two rays land at \(w_t\) and,
together with \(w_t\), separate \(\mathcal I_t\setminus\{w_t\}\)
from \(\overline{\mathbb D}\setminus\{w_t\}\).
\end{enumerate}
\end{proposition}

\begin{proof}
Write \(\theta=\theta^-(t)\) and \(\theta'=\theta^+(t)\). Both angles are
rational by \eqref{eq:endpoint-dynamics}. By Lemma~\ref{lem:limiting-rays},
the \(\phi\)-images of their rays land at \(w_t\). By cyclic order,
any ray whose \(\phi\)-image lands at \(w_t\) has angle in
\([\theta,\theta']\). If \(\theta=\theta'\), this ray is unique.
Also \(\mathcal I_t=\{w_t\}\) by Lemmas~\ref{lem:limiting-rays}
and~\ref{lem:model}.

Suppose \(\theta\ne\theta'\). The external rays \(R_f(\theta)\) and
\(R_f(\theta')\) land \cite[Theorem~18.10]{Mil06}.
Lindel\"of's theorem applied to \(\phi^{-1}\) \cite[Theorem~6.3]{McM94}
identifies their landing points with the radial limit
\[
 x=\lim_{r\searrow1}\phi^{-1}(r w_t)\in\partial E .
\]
Thus the rays \(R_f(\theta)\) and \(R_f(\theta')\), together with \(x\),
form a rational ray pair.

The two rays define the same access to \(E\) at \(x\), since their
\(\phi\)-images land at \(w_t\). Hence one sector of the rational ray
pair is disjoint from \(E\). Let \(W\) be this sector. Then
\[
 \mathcal I_t\setminus\{w_t\}=\phi(I_t\setminus E)=\phi(W\cap K_f)
 \ne\emptyset.
\]
The first equality follows from Lemma~\ref{lem:model}. These identities
give both separation statements. By cyclic order, any other rational
ray pair whose two \(\phi\)-images land at \(w_t\) cuts off a proper
subinterval of \((\theta,\theta')\) on the side disjoint from \(E\).
The sector for that pair misses a point of \(I_t\setminus E\),
proving uniqueness.
\end{proof}

\begin{proposition}\label{prop:irrational}
If \(t\in\mathbb R/\mathbb Z\) is irrational, then \(I_t\subset E\).
\end{proposition}

\begin{proof}
For \(t\in\mathbb R/\mathbb Z\), let \(\Delta(t)\) be the angular width
of the counterclockwise arc \([\theta^-(t),\theta^+(t)]\). We first show that
\[
 \Delta(\delta t)=0\quad\Longrightarrow\quad\Delta(t)=0.
\]
If \(\Delta(\delta t)=0\), then by \eqref{eq:endpoint-dynamics} \(f\)
maps \(R_f(\theta^-(t))\) and \(R_f(\theta^+(t))\) onto the same
external ray. Thus for all sufficiently small \(s>0\),
\[
 F(\gamma_{\theta^-(t)}(s))=F(\gamma_{\theta^+(t)}(s)).
\]
By Lemma~\ref{lem:limiting-rays}, \(\gamma_{\theta^\pm(t)}(s)\to w_t\)
as \(s\searrow0\). Since \(F\) is univalent near \(w_t\), these two
points coincide for small \(s>0\), giving \(\theta^-(t)=\theta^+(t)\).

For irrational \(t\), the labels \(\delta^n t\) are distinct, so the
corresponding arcs have disjoint interiors.
Hence \(\sum_{n\ge0}\Delta(\delta^n t)\le1\), so \(\Delta(\delta^n t)\to0\).
For all sufficiently large \(n\), \eqref{eq:endpoint-dynamics} gives
\[
 \Delta(\delta^{n+1}t)=d\,\Delta(\delta^n t).
\]
Thus \(\Delta(\delta^n t)=0\) for all sufficiently large \(n\).
The implication above then gives \(\Delta(t)=0\),
so \(I_t\subset E\) by Lemma~\ref{lem:limiting-rays}.
\end{proof}

\begin{proof}[Proof of Proposition~\ref{pro:main}]
The original polynomial \(f\) and its iterate chosen in
Section~\ref{sec:external} have the same filled Julia set and external rays.
Given \(z\in K_f\setminus E\), Lemma~\ref{lem:model} gives a unique
\(t\) with \(\phi(z)\in\mathcal I_t\setminus\{w_t\}\).
By Proposition~\ref{prop:irrational}, \(t\) is rational.
Let \(x\in\partial E\) be the root of the rational ray pair from
Proposition~\ref{prop:rational}. This pair separates \(z\) from
\(E\setminus\{x\}\).
\end{proof}

\begin{proof}[Proof of Corollary~\ref{cor:limbs}]
By Proposition~\ref{pro:main}, each \(z\in K_f\setminus E\) lies in a sector
\(W\) disjoint from \(E\) and bounded by a rational ray pair with root
\(x\in\partial E\). Only finitely many rational rays land at \(x\)
\cite{Kiw01}, so we may take \(W\) maximal at \(x\).
By definition, \(K_f\cap W=L\setminus\{x\}\) for the corresponding limb
\(L\). Distinct maximal sectors are disjoint by cyclic order at a common
root and by noncrossing of the ray pairs at distinct roots.

Let \(y=f(x)\in\partial E\). If the two boundary rays of \(W\) had
the same image, every point of \(E\setminus\{y\}\) sufficiently close
to \(y\) would have a preimage in \(W\) near \(x\). Since
\(f^{-1}(E)=E\) near \(E\), this would contradict \(W\cap E=\emptyset\).
Thus the image rays are distinct and bound a sector locally disjoint
from \(E\) at \(y\), hence disjoint from \(E\) by connectedness.
If this sector were not maximal at \(y\), a larger sector disjoint
from \(E\) would lift locally to a sector \(W'\supsetneq W\) at \(x\)
also disjoint from \(E\), contrary to the choice of \(W\).
\end{proof}

\section{Maximal growing trees and renormalization}\label{sec:growing-tree}
Let \(z_*\) be a nonrepelling fixed point of \(f\). We first construct
the maximal growing tree at \(z_*\) and establish its basic properties, and then
 use Corollary~\ref{cor:limbs} and these properties to prove
Theorem~\ref{thm:growing-tree}.

We begin with the \emph{seed} at \(z_*\). For an attracting or parabolic
fixed point, the seed is the closure of the union of its immediate
basins \cite{CWY25}. For a Siegel or Cremer fixed point, it is the
mother hedgehog defined below.

Suppose that \(z_*\) is irrationally indifferent and let
\(H\supsetneq\{z_*\}\) be a full continuum. We call \(H\) a
\emph{hedgehog} at \(z_*\) if \(f\) and its local inverse fixing \(z_*\)
are univalent near \(H\) and both map \(H\) onto itself.
Let \(\Lambda\) be the family
of hedgehogs at \(z_*\). By P\'erez-Marco \cite[Theorem~1]{PM97},
\(\Lambda\ne\emptyset\), and by \cite[\S2.2]{BCL16},
\begin{equation}\label{eq:hedgehog-periodic}
 \text{the point \(z_*\) is the only periodic point in each \(H\in\Lambda\).}
\end{equation}
Following Childers \cite{Chi08}, we define the \emph{mother hedgehog} by
\[
 M_*=\overline{\bigcup_{H\in\Lambda}H}.
\]
Then \(f(M_*)=M_*\). If \(z_*\) is a Siegel point, \(M_*\) contains
the Siegel disk \(\Delta_*\) about \(z_*\).

\begin{lemma}\label{lem:mother-hedgehog}
The intersection of \(M_*\) with the Fatou set is empty if \(z_*\)
is a Cremer point and equals \(\Delta_*\) if \(z_*\) is a Siegel point.
In particular, \(\partial M_*\subset J_f\).
\end{lemma}
\begin{proof}
Fix \(H\in\Lambda\) and \(x\in H\setminus J_f\). The orbit of \(x\)
enters a periodic attracting basin, a parabolic basin or a Siegel disk.
In the first two cases, the corresponding periodic point would belong
to \(H\) by compactness, contradicting \eqref{eq:hedgehog-periodic}.
Thus \(y=f^n(x)\) lies in a periodic Siegel disk \(U\). It follows that either \(y\)
is the center of \(U\) or its orbit under the first return is dense
in a Jordan curve around the center. Since \(H\) is full, the center
belongs to \(H\) in both cases and must be \(z_*\) by
\eqref{eq:hedgehog-periodic}. Hence \(U=\Delta_*\), and the injectivity
of \(f^n|_H\) gives \(x\in\Delta_*\). Then the lemma follows since
\(\Delta_*\subset M_*\) in the Siegel case.
\end{proof}

Let \(U_*\) be the immediate basin of \(z_*\) when \(z_*\) is attracting.
For a parabolic periodic point \(x\), let \(B(x)\) be the union of its
immediate parabolic basins. The seed at \(z_*\) is defined as 
\begin{equation}\label{eq:tree-seed}
 A_0=
 \begin{cases}
 \overline{U_*}, & \text{if \(z_*\) is attracting},\\
 \overline{B(z_*)}, & \text{if \(z_*\) is parabolic},\\
 M_*, & \text{if \(z_*\) is Siegel or Cremer}.
 \end{cases}
\end{equation}
For an \(f\)-invariant continuum \(A\subset K_f\), let \(\mathcal P(A)\)
be the component of \(f^{-1}(A)\) containing \(A\). Set
\[
 \mathcal G(A)=\overline{\bigcup_{k\ge1}\mathcal P^k(A)}.
\]
The level-\(1\) growing tree at \(z_*\) is \(K_1=\mathcal G(A_0)\).
For \(n\ge1\), we inductively define
\[
 A_n=K_n\cup
 \bigcup_{\substack{x\in K_n\\ x\text{ parabolic periodic}}}
 \overline{B(x)},\qquad K_{n+1}=\mathcal G(A_n).
\]
We call \(K_n\) the \emph{level-\(n\) growing tree} at \(z_*\).
Clearly \(K_n\subset K_{n+1}\) and \(f(K_n)=K_n\).

\begin{lemma}\label{lem:tree-stabilization}
There exists \(N\ge1\) such that \(K_n=K_N\) for all \(n\ge N\).
We call \(K_{\max}=K_N\) the \emph{maximal growing tree} at \(z_*\).
\end{lemma}
\begin{proof}
Since there are only finitely many parabolic cycles, there exists
\(n_0\ge1\) such that \(A_n=K_n\) for all \(n\ge n_0\).
For such \(n\), let \(d_n\) be the minimum number of preimages in
\(K_n\) of a point of \(K_n\), counted with multiplicity. Whenever
\(K_n\subsetneq K_{n+1}\), we have \(\mathcal P(K_n)\supsetneq K_n\).
Thus \(d_n<\deg(f:\mathcal P(K_n)\to K_n)\le d_{n+1}\), where the
last inequality follows by successive pullbacks and passage to the
closure. Since \(d_n\le d\), we have \(K_N=K_{N+1}\) for some \(N\ge n_0\).
\end{proof}

\begin{proposition}\label{prop:tree-properties}
The maximal growing tree \(K_{\max}\) has the following properties.
\begin{enumerate}
\renewcommand{\labelenumi}{\textup{(\arabic{enumi})}}
\item \(K_{\max}\) is the filled Julia set of a polynomial-like
restriction \(g=f|_U:U\to V\) of degree at least two with \(z_*\in U\Subset V\).
\item \(K_{\max}\) has no repelling periodic cutpoint.
\item If \(x\) is a parabolic periodic cutpoint of \(K_{\max}\), every
component of \(K_{\max}\setminus\{x\}\) not containing \(z_*\) contains
an immediate parabolic basin of \(x\).
\item Every nonrepelling periodic point in \(K_{\max}\) other than
\(z_*\) is parabolic with multiplier \(1\).
\end{enumerate}
\end{proposition}

We use the following lemma to prove the proposition.
\begin{lemma}\label{lem:tree-avoidance}
Let \(z_*\in A\subset K_f\) be an $f$-invariant continuum 
and set \(K=\mathcal G(A)\).
\begin{enumerate}
\renewcommand{\labelenumi}{\textup{(\alph{enumi})}}
\item Let \(\Gamma\) be a finite union of closed periodic external rays
and \(W\) a component of \(\mathbb C\setminus\Gamma\).
If \(A\cap W=\emptyset\), then \(K\cap W=\emptyset\).
\item Let \(x\ne z_*\) be a repelling or parabolic point of period \(p\).
Let \(\Gamma_x\) be the union of all closed external rays landing at \(x\)
and \(S_x\) the component of \(\mathbb C\setminus\Gamma_x\) containing
\(z_*\). If \(A\subset\overline{S_x}\), then \(K\subset\overline{S_x}\).
If in addition \(x\in K\), then \(f^p\) fixes every ray landing at \(x\).
\end{enumerate}
\end{lemma}
\begin{proof}
(a) Choose \(m\ge1\) so that \(f^m\) fixes every ray of \(\Gamma\).
For \(k\ge1\), let \(E_k=\mathcal P^k(A)\). We claim that
\(E_k\cap W=\emptyset\) for all \(k\ge1\). Suppose \(E_j\) meets \(W\)
for some \(j\ge1\). Since \(E_j\) is connected and contains \(A\),
\(E_j\cap W\) accumulates at a point \(x\in\partial W\cap J_f\).
The map \(f^{jm}\) is conformal near
\(x\) and fixes the boundary rays at \(x\). Thus \(f^{jm}(E_j)=A\)
meets \(W\), a contradiction. The claim gives \(K\cap W=\emptyset\).

(b) Apply (a) to all components of \(\mathbb C\setminus\Gamma_x\)
other than \(S_x\). Since \(\Gamma_x\cap K_f=\{x\}\), we obtain
\(K\subset\overline{S_x}\). Now suppose \(x\in K\). Take a sequence
\(x_i\in K\cap S_x\) converging to \(x\). A nontrivial cyclic permutation
of the rays under \(f^p\) would map the germ of \(S_x\) at \(x\) to a
different sector. Hence \(f^p(x_i)\notin\overline{S_x}\) for all large
\(i\). This contradicts the fact that \(f^p(K)=K\).
\end{proof}

\begin{proof}[Proof of Proposition~\ref{prop:tree-properties}]
Write \(K=K_{\max}\). By construction, \(\mathcal P(K)=K\) and
\(B(x)\subset K\) for every parabolic periodic point \(x\in K\).
By Lemma~\ref{lem:mother-hedgehog} and \eqref{eq:tree-seed},
\(\partial A_0\subset J_f\). This property is preserved at each
step of the construction, so \(\partial K\subset J_f\).

Let \(D\) be a bounded periodic Fatou component disjoint from \(K\)
or a Cremer periodic point other than \(z_*\). We claim that finitely
many closed periodic rays have a complementary component containing
\(D\) and disjoint from \(K\).

By Kiwi's separation lemma \cite[Lemma~3.1]{Kiwi00}, a finite union
\(\Gamma\) of closed periodic rays separates the bounded periodic Fatou
components and the Cremer periodic points into distinct complementary
components.
Let \(W\) be the component of \(\mathbb C\setminus\Gamma\) containing
\(D\). If \(z_*\) is attracting or parabolic, its immediate basins
avoid \(W\). Otherwise each
\(H\in\Lambda\) contains \(z_*\) and avoids the landing points of
these rays by \eqref{eq:hedgehog-periodic}. Thus \(A_0\cap W=\emptyset\).
By Lemma~\ref{lem:tree-avoidance}(a), \(K_1\cap W=\emptyset\).
The construction of $K_n$ adds no immediate parabolic basin in \(W\). Then repeated
use of Lemma~\ref{lem:tree-avoidance}(a) gives \(K\cap W=\emptyset\).

(1) If \(K=K_f\), equipotentials give the required restriction.
Suppose \(K\ne K_f\).
By the criterion following Definition~\ref{def:stable}, it suffices to
show that \(K\) is full and \(\deg(f|_K)\ge2\).
Suppose \(B\) is a bounded component of \(\mathbb C\setminus K\).
Since \(B\subset K_f\) and \(\partial B\subset J_f\), it is a Fatou
component. Its periodic image \(D=f^j(B)\) satisfies \(\partial D\subset K\).
If \(D\) were disjoint from \(K\), the preceding claim would put
\(\partial D\) in the finite set \(\Gamma\cap K_f\). Hence \(D\subset K\).
Since \(\overline B\) meets \(K\), we have \(B\subset\mathcal P^j(K)=K\),
a contradiction.

If \(z_*\) is attracting or parabolic, \(A_0\) contains a critical point.
Otherwise suppose \(\deg(f|_K)=1\). Since \(K\) is full, there is a Jordan
domain \(U\supset K\) such that \(f\) and its inverse fixing \(z_*\)
are univalent near \(\overline U\). By \cite[Theorem~1]{PM97}, some
\(H\in\Lambda\) lies in \(\overline U\) and meets \(\partial U\),
contrary to \(H\subset M_*\subset K\).

(2) and (3) Let \(x\) be a repelling or parabolic periodic cutpoint of
\(K\). Apply the straightening theorem \cite{DH85} to the restriction
from (1) and identify \(K\) and
its subsets with their images under the straightening.
The components of \(K\setminus\{x\}\) correspond to the sectors between
consecutive rays landing at \(x\) \cite[Corollary~6.9]{McM94}. The proof of
Lemma~\ref{lem:tree-avoidance}(a) applies unchanged, since all the
pullbacks in the construction lie in \(K\).

Suppose a sector \(W\) between consecutive rays landing at \(x\)
contains neither \(z_*\) nor an immediate parabolic basin of \(x\).
Then \(A_0\cap W=\emptyset\) by
\eqref{eq:hedgehog-periodic} and \eqref{eq:tree-seed}.
By Lemma~\ref{lem:tree-avoidance}(a), \(K_1\cap W=\emptyset\).
If \(K_n\cap W=\emptyset\), any basin adjoined in \(W\) would have
its root in \(\partial W\cap K=\{x\}\). Hence \(A_n\cap W=\emptyset\).
Lemma~\ref{lem:tree-avoidance}(a) then gives \(K_{n+1}\cap W=\emptyset\).
Thus \(K\cap W=\emptyset\), a contradiction.

(4) We return to the original plane. The argument with Kiwi's
separation lemma excludes from \(K\) all attracting and Siegel periodic
points other than \(z_*\). Thus any nonrepelling
periodic point \(x\in K\) other than \(z_*\) is parabolic. Let \(p\)
be its period. By the Snail Lemma applied to the local inverse, it
suffices to show that \(f^p\) fixes every external ray landing at \(x\).

Let \(n\ge1\) be minimal with \(x\in K_n\). If \(n=1\), apply
Lemma~\ref{lem:tree-avoidance}(b) to \(A_0\subset\overline{S_x}\).
If \(n>1\), then \(K_{n-1}\subset S_x\), so \(A_{n-1}\subset
\overline{S_x}\). Since \(x\in K_n\), Lemma~\ref{lem:tree-avoidance}(b)
again shows that \(f^p\) fixes every external ray landing at \(x\).
\end{proof}

\begin{proof}[Proof of Theorem~\ref{thm:growing-tree}]
\(\textup{(i)}\Rightarrow\textup{(ii)}\).
Suppose \(f\) has a \(1\)-renormalization \(g\) with \(z_*\in E=K_g\).
Take a limb of \(E\) and iterate its boundary rays until both are
periodic. By Corollary~\ref{cor:limbs}, the resulting rays still
define a limb of \(E\). Its root \(x\) is a periodic cutpoint of \(K_f\).
If \(x\) is repelling, this contradicts (P1). If \(x\) is
parabolic, all its immediate basins lie in \(E\). The sector disjoint
from \(E\) contains neither \(z_*\) nor any of these basins, contrary
to (P3).

\(\textup{(ii)}\Rightarrow\textup{(iii)}\).
If \(K_{\max}\ne K_f\), Proposition~\ref{prop:tree-properties}(1)
yields a \(1\)-renormalization at \(z_*\).

\(\textup{(iii)}\Rightarrow\textup{(i)}\).
This follows from Proposition~\ref{prop:tree-properties}(2)--(4).\vspace{3pt}

Finally, let \(f_n\in\mathcal H_d\) converge to \(f\) and their
attracting fixed points \(z_n\) converge to \(z_*\). Suppose \(f\)
admits a \(1\)-renormalization at \(z_*\). Then there are disks
\(z_*\in U\Subset V\) such that \(f:U\to V\) is proper of degree \(d_0<d\).
For all large \(n\), perturbing \(f\) to \(f_n\) gives a proper map
\(f_n:U_n\to V\) of degree \(d_0\), with \(z_n\in U_n\Subset V\).
The filled Julia set of this restriction contains \(z_n\) and its
immediate basin. Since  \(f_n\) has
degree \(d\) on the immediate basin of \(z_n\), we have $d_0=d$, a contradiction.
\end{proof}

\enlargethispage{\baselineskip}
\noindent\textbf{Acknowledgments.}
The authors thank Guizhen Cui for his suggestions and helpful discussions.

\section*{AI disclosure}
The authors used OpenAI's GPT-6.2 Astra to help develop the proofs and
revise this paper. The authors take full responsibility for the content of this paper.

\end{document}